\documentclass[11pt]{article}

\usepackage[T1]{fontenc}
\usepackage[utf8]{inputenc}
\usepackage[english]{babel}
\usepackage{amsmath,amssymb,amsthm,mathtools}
\usepackage[left=3cm,right=3cm,top=2.8cm,bottom=2.8cm]{geometry}
\usepackage{tikz}
\usepackage[colorlinks=true,linkcolor=blue,citecolor=blue,urlcolor=blue]{hyperref}

\newtheorem{theorem}{Theorem}[section]
\newtheorem{lemma}[theorem]{Lemma}
\newtheorem{proposition}[theorem]{Proposition}
\newtheorem{corollary}[theorem]{Corollary}

\theoremstyle{definition}
\newtheorem{definition}[theorem]{Definition}
\newtheorem{example}[theorem]{Example}
\theoremstyle{remark}
\newtheorem{remark}[theorem]{Remark}

\newcommand{\R}{\mathbb{R}}
\newcommand{\E}{\mathbb{E}}
\renewcommand{\P}{\mathbb{P}}
\DeclareMathOperator{\conv}{conv}

\DeclareMathOperator{\Span}{span}
\DeclareMathOperator{\rank}{rank}
\DeclareMathOperator{\Sym}{Sym}
\DeclareMathOperator{\GL}{GL}
\DeclareMathOperator{\Var}{Var}

\newcommand{\ones}{\mathbf{1}}
\newcommand{\eqd}{\overset{d}{=}}

\title{The Sylvester-Radon problem for random walks\\ and linear images of Gaussian samples}

\author{Kseniia Barysheva}

\begin{document}
\maketitle

\begin{abstract}
We solve the Sylvester--Radon problem in two settings. For configurations
$S=XA$, where the columns of $X$ are $d+2$ independent standard Gaussian
points and $A$ is a fixed invertible matrix, we construct a Gaussian Gale
dual vector with an explicit covariance matrix and reduce the problem to a
Gaussian orthant probability. This contains the theorem of Frick, Newman,
and Pegden on Youden's demon problem as the special
case $A=I$. For random walks with exchangeable increments in general
position, we derive the universal distribution of the size of the smaller
Radon part in terms of Eulerian numbers. This distribution was independently
obtained by Kabluchko and Panzo through expected face
numbers; our proof is a direct combinatorial argument based on Gale duality
and cyclic ascents. As consequences, we obtain the distribution of the
complete face vector of the convex hull, the expected number of facets, and
a  limit theorem.
\end{abstract}



\section{Introduction}\label{sec:intro}

Sylvester's Four Point problem, posed in 1864 \cite{sylvester1864}, asks for
the probability that four random points in the plane are in convex position,
and it is commonly regarded as the starting point of the theory of random
polytopes; see \cite{pfiefer1989} for the early history. For points sampled
independently and uniformly from a planar convex body $K$ the answer depends
on $K$: it equals $2/3$ for a triangle and $1-\frac{35}{12\pi^2}\approx 0.7045$
for a disk, and Blaschke \cite{blaschke1917} proved that these two bodies are
extremal. Kingman \cite{kingman1969} evaluated the natural $d$-dimensional
analogue, the probability that $d+2$ uniform points in a $d$-ball are in
convex position, and B\'ar\'any \cite{barany1999} determined the asymptotic
behaviour of the convex-position probability for $n$ uniform points in a
planar convex body. For Gaussian samples much less is known: Maehara
\cite{maehara1978} and Blatter \cite{blatter2008} showed that four independent
standard Gaussian points in $\R^2$ are in convex position with probability
$\frac{6}{\pi}\arcsin\frac13\approx 0.649$. General background on these
questions can be found in \cite{schneider2017,matousek02}.

Whether $d+2$ points in general position in $\R^d$ are in convex position is
governed by the classical theorem of Radon.

\begin{theorem}[Radon \cite{radon1921}]\label{thm:radon}
Any set of $d+2$ points in $\R^d$ can be partitioned into two disjoint subsets
whose convex hulls intersect. If the points are in general position, this
partition is unique.
\end{theorem}

Here and throughout, \emph{general position} means general affine position: no
$d+1$ of the points lie in a common affine hyperplane. For points
$x_1,\dots,x_{d+2}$ in general position the unique partition of
Theorem~\ref{thm:radon} is called \emph{the Radon partition}, and we denote by
$\tau_x$ the number of points in its smaller part, so that
$1\le\tau_x\le\lfloor\frac{d+2}{2}\rfloor$. The points fail to be in convex
position exactly when one of them lies in the convex hull of the others, that
is, exactly when $\tau_x=1$. Following Frick, Newman and Pegden
\cite{frick2024youdensdemonsylvestersproblem}, we call the problem of
determining the distribution of $\tau_X$ for a random configuration
$X_1,\dots,X_{d+2}$ the \emph{Sylvester-Radon problem}; it refines the
Sylvester problem. (The number of Radon partitions of $n>d+2$ points in
general position was determined by Cover \cite{cover1965} and Eckhoff
\cite{Eckhoff1969}; for $n=d+2$ the present normalization is convenient.)

For independent standard Gaussian points, Frick, Newman and Pegden
\cite{frick2024youdensdemonsylvestersproblem} reduced the Sylvester-Radon
problem to \emph{Youden's demon problem} on order statistics: for independent
standard Gaussian random variables $Z_1,\dots,Z_n$ with sample mean $\bar Z$
and order statistics $Z_{(1)}<\dots<Z_{(n)}$, Youden's demon problem asks for
the probabilities $\P\bigl(Z_{(k)}<\bar Z<Z_{(k+1)}\bigr)$, studied by David
\cite{davidsamplemean63}; a solution in closed form was recently obtained by
Kuchelmeister \cite{kuchelmeister2024}, see also
\cite[Section~3.3]{kabluchkopanzo2026}, and unimodality properties of the
resulting distribution were established in \cite{chan2025unimodality}.

\begin{theorem}[\cite{frick2024youdensdemonsylvestersproblem}]\label{thm:fnp}
Let $X_1,\dots,X_{d+2}$ be independent standard Gaussian points in $\R^d$ and
let $Z_1,\dots,Z_{d+2}$ be independent standard Gaussian random variables.
For every $k$ with $1\le k<\frac{d+2}{2}$,
\[
\P(\tau_X=k)=2\,\P\bigl(Z_{(k)}<\bar Z<Z_{(k+1)}\bigr),
\]
and if $d$ is even and $k=\frac{d+2}{2}$, then
$\P(\tau_X=k)=\P\bigl(Z_{(k)}<\bar Z<Z_{(k+1)}\bigr)$.
\end{theorem}

A different one-parameter family of dependent configurations was treated by
Panzo \cite{panzo2024sylvestersproblemrandomwalks}: the initial $d+2$ points
of a random walk. Using the results of Kabluchko, Vysotsky and Zaporozhets on
convex hulls of random walks \cite{convhulls,Expectednumberoffaces}, he proved
that for a random walk in $\R^d$ whose increment distribution assigns zero
probability to every affine hyperplane, the first $d+2$ points of the walk are
in convex position with probability
\begin{equation}\label{eq:panzo}
1-\frac{2}{(d+1)!},
\end{equation}
and that the same holds for exchangeable random bridges of length $d+2$.
Remarkably, \eqref{eq:panzo} does not depend on the increment distribution.

The present paper generalizes both results. Our first main theorem solves the
Sylvester-Radon problem, in the sense of an explicit reduction to a Gaussian
orthant probability, for \emph{arbitrary invertible linear mixtures} of a
Gaussian sample. Throughout, $X$ denotes the $d\times(d+2)$ matrix whose
columns are the points $X_i$, and $\ones=(1,\dots,1)^T\in\R^{d+2}$.

\begin{theorem}\label{thm:main-gauss}
Let $X_1,\dots,X_{d+2}$ be independent standard Gaussian points in $\R^d$, let
$A\in\GL_{d+2}(\R)$, and let $S=XA$, so that $S_j=\sum_{i=1}^{d+2}A_{ij}X_i$
for $1\le j\le d+2$. Put
\[
w=(A^{-1})^{T}\ones,\qquad
P_w=I_{d+2}-\frac{w w^{T}}{\lvert w\rvert^{2}},\qquad
\Sigma_A=A^{-1}P_w\,(A^{-1})^{T}.
\]
Then almost surely the points $S_1,\dots,S_{d+2}$ are in general position,
and, on a suitable enlargement of the probability space, there is a random
vector $G^{S}\sim\mathcal N(0,\Sigma_A)$ which is almost surely a Gale dual
vector of $(S_1,\dots,S_{d+2})$. Consequently, for $1\le k<\frac{d+2}{2}$,
\[
\P(\tau_S=k)=2\,\P\bigl(\eta\ \text{has exactly $k$ positive coordinates}\bigr),
\qquad \eta\sim\mathcal N(0,\Sigma_A),
\]
and $\P(\tau_S=k)=\P(\eta\ \text{has exactly $k$ positive coordinates})$ if
$d$ is even and $k=\frac{d+2}{2}$.
\end{theorem}

Taking $A=I$ gives $w=\ones$ and $\Sigma_I=I-\frac{1}{d+2}\ones\ones^T$, the
covariance of $(Z_1-\bar Z,\dots,Z_{d+2}-\bar Z)$, so
Theorem~\ref{thm:main-gauss} contains Theorem~\ref{thm:fnp}. Taking $A$ to be
the ``partial sums'' matrix produces a Gaussian random walk, and
block-diagonal choices of $A$ produce several independent Gaussian walks with
$d+2$ points in total; the resulting explicit sign-pattern problems are worked
out in Section~\ref{sec:gauss}. Random Gale diagrams of a related kind were
recently used by Schneider \cite{schneider2021} to generate neighborly
polytopes.

Our second main theorem concerns random walks with \emph{exchangeable}
increments; here the answer turns out to be universal, i.e.\ not to depend
on the distribution of the increments at all. Recall that
random vectors $X_1,\dots,X_n$ are exchangeable if
$(X_{\sigma(1)},\dots,X_{\sigma(n)})\eqd(X_1,\dots,X_n)$ for every permutation
$\sigma\in\Sym(n)$, and that the \emph{Eulerian number} $A(n,j)$ is the number
of permutations of $\{1,\dots,n\}$ with exactly $j$ ascents.

\begin{theorem}\label{thm:main-walk}
Let $X_1,\dots,X_{d+2}$ be exchangeable random vectors in $\R^d$ and let
$S_i=X_1+\dots+X_i$ for $1\le i\le d+2$. Assume
\begin{itemize}
\item[\textup{(GP)}] almost surely, the points $S_1,\dots,S_{d+2}$ are in
general position.
\end{itemize}
Then for every $k$ with $1\le k<\frac{d+2}{2}$,
\[
\P(\tau_S=k)=\frac{2A(d+1,k-1)}{(d+1)!},
\]
and if $d$ is even and $k=\frac{d+2}{2}$, then
$\P(\tau_S=k)=\frac{A(d+1,k-1)}{(d+1)!}$.
\end{theorem}

Since $A(d+1,0)=1$, the case $k=1$ of Theorem~\ref{thm:main-walk} recovers
Panzo's formula \eqref{eq:panzo}, now for all exchangeable increment sequences
satisfying (GP); for independent increments, (GP) follows from the hyperplane
condition of \cite{panzo2024sylvestersproblemrandomwalks}
(Lemma~\ref{lem:hy-gp} below). Because exchangeability, rather than
independence, is the only distributional assumption, random bridges are
covered by exactly the same statement (Corollary~\ref{cor:bridge}). The proof
is a reduction, through Gale duality, to a counting problem for cyclic ascents
of a random circular sequence, which is solved by Eulerian numbers. One step
is not routine: general position alone does not exclude ties among the
relevant dual quantities, and it is exchangeability that makes them almost
surely distinct (Lemma~\ref{lem:noties}). No such difficulty arises for
independent Gaussian points.

Gale duality translates the value of $\tau$ for $d+2$ points into complete
combinatorial information about their convex hull. This yields the exact
distribution of the full face vector of the convex hull of the walk.

\begin{theorem}\label{thm:main-faces}
Under the assumptions of Theorem~\ref{thm:main-walk}, let
$C=\conv(S_1,\dots,S_{d+2})$ and let $f_m(C)$ denote the number of
$m$-dimensional faces of $C$. For $1\le k\le\frac{d+2}{2}$ define
\[
\varphi_m(k)=\binom{d+2}{m+1}-\binom{d+2-k}{d+1-m}-\binom{k}{d+1-m},
\qquad 0\le m\le d-1 .
\]
Then almost surely $\bigl(f_0(C),\dots,f_{d-1}(C)\bigr)
=\bigl(\varphi_0(\tau_S),\dots,\varphi_{d-1}(\tau_S)\bigr)$, and consequently,
for $1\le k<\frac{d+2}{2}$,
\[
\P\Bigl(f_m(C)=\varphi_m(k)\ \text{for all } 0\le m\le d-1\Bigr)
=\frac{2A(d+1,k-1)}{(d+1)!},
\]
with the right-hand side replaced by $\frac{A(d+1,k-1)}{(d+1)!}$ if $d$ is
even and $k=\frac{d+2}{2}$. In particular, $C$ has exactly $k(d+2-k)$ facets
if and only if $\tau_S=k$, almost surely.
\end{theorem}

From Theorem~\ref{thm:main-faces} we deduce that the expected number of facets
equals $\frac{(d+2)(3d+5)}{12}$ (Corollary~\ref{cor:expected-facets}); expected
face numbers of convex hulls of random walks with arbitrarily many steps were
computed, by very different methods, in \cite{Expectednumberoffaces}. Finally,
in Section~\ref{sec:asymptotics} we derive the asymptotics
\[
\P(\tau_S=k)\ \sim\ \sqrt{\frac{2}{\pi(d+1)}}\,
\Bigl(\frac{ek}{d+1}\Bigr)^{d+1},\qquad d\to\infty\ \ (k\ \text{fixed}),
\]
compare it with the Gaussian i.i.d.\ case, where by
\cite{davidsamplemean63,frick2024youdensdemonsylvestersproblem} the
corresponding probability decays only like $d^{-d/2}$ up to exponential
factors, and prove a half-normal limit theorem for
$\frac{d+2}{2}-\tau_S$ (Corollary~\ref{cor:clt}).

\medskip

\noindent\textbf{Relation to the work of Kabluchko and Panzo.}
At the level of results, the random-walk statements in
Theorems~\ref{thm:main-walk} and~\ref{thm:main-faces} coincide with the
corresponding result of Kabluchko and Panzo
\cite[Theorem~3.17]{kabluchkopanzo2026}; thus, these two theorems are not
claimed here as new distributional formulas relative to that work.
Kabluchko and Panzo study the \emph{refined Sylvester problem}: by a
classical result described in Gr\"unbaum's book
\cite[Section~6.1]{gruenbaum2003}, a simplicial $d$-polytope with at most
$d+2$ vertices has one of $\lfloor d/2\rfloor+1$ combinatorial types
$T^d_0,\dots,T^d_{\lfloor d/2\rfloor}$, where $T^d_m$ is characterized by
having $(m+1)(d+1-m)$ facets.
For $d+2$ points in general position, the type of the convex hull is
$T^d_{\tau-1}$, where $\tau$ is the size of the smaller Radon part.
To make the equivalence in the random-walk setting explicit, translating
the configuration $(S_1,\dots,S_{d+2})$ by $-S_1$ gives $(0,X_2,X_2+X_3,\dots,X_2+\cdots+X_{d+2}),$ which is the normalization used in
\cite[Theorem~3.17]{kabluchkopanzo2026}.
Under the correspondence $m=k-1$, their probability for the type $T^d_m$
is exactly the probability $\P(\tau_S=k)$ in
Theorem~\ref{thm:main-walk}: the factor is $2$ when
$k<(d+2)/2$ and $1$ in the balanced case $k=(d+2)/2$.
Moreover, since the combinatorial type determines the complete face
lattice, and hence the full $f$-vector, Theorem~\ref{thm:main-faces} is an
equivalent reformulation of the same result rather than a stronger
distributional statement.
The half-normal limit in Section~6 is likewise equivalent to
\cite[Corollary~3.21]{kabluchkopanzo2026}, while
Corollary~\ref{cor:expected-facets} recovers the facet component of the
$n=d+2$ specialization of the expected $f$-vector formulas for random
walks in \cite{Expectednumberoffaces}.
The fixed-$k$ asymptotic in Section~6 and its comparison with the
i.i.d.\ Gaussian model do not appear to be stated in
\cite{kabluchkopanzo2026}.

The results of the present paper were obtained independently of the work
of Kabluchko and Panzo, and the proofs are substantially different.
Their proof of the random-walk formula is a method of moments on the level
of $f$-vectors: the type probabilities are recovered by inverting a
triangular system of linear relations between them and the expected face
numbers $\E f_0,\dots,\E f_{\lfloor d/2\rfloor}$, into which the expected
$f$-vector formulas of \cite{Expectednumberoffaces}, expressed through
Stirling numbers of the first kind, are substituted.
The proof given here is instead a direct, realization-level argument based
on Gale duality and cyclic ascents and uses no expected-face-number input.
Exchangeability therefore allows us to average over all
permutations of the circular dual configuration, reducing the distribution
of the Radon-part sizes to the Eulerian enumeration of cyclic ascents.
Thus, relative to \cite{kabluchkopanzo2026}, the contribution of the
random-walk part is a new direct proof and a pathwise explanation of the
Eulerian distribution, rather than a new formula for the distribution
itself.

The same duality approach also yields
Theorem~\ref{thm:main-gauss} for arbitrary invertible linear mixtures of
Gaussian samples.
For $A=I$, Theorem~\ref{thm:main-gauss} reduces to the result of Frick,
Newman and Pegden relating the Sylvester--Radon problem for an i.i.d.\
Gaussian sample to Youden's demon problem; this is the special case stated
above as Theorem~\ref{thm:fnp}. Kabluchko and Panzo also treat i.i.d.\
Gaussian points: they determine the probabilities of the combinatorial
types in \cite[Theorem~3.2]{kabluchkopanzo2026} and use the
Frick--Newman--Pegden correspondence in their discussion of Youden's
demon problem. The new distributional result here is the extension from
$A=I$ to arbitrary $A\in\mathrm{GL}_{d+2}(\mathbb R)$: we construct a
Gaussian Gale dual with an explicit covariance matrix and reduce the
Sylvester--Radon problem for $S=XA$ to a Gaussian orthant probability.
This extension, as well as its application to several independent Gaussian
walks in Section~3.1, has no counterpart in
\cite{kabluchkopanzo2026}.

For further recent work around this circle of questions, see
\cite{chan2025unimodality,kabluchko2026cones,white2025radon}.

\medskip
The paper is organized as follows. Section~\ref{sec:prelim} collects the
required facts about Gale duality for $d+2$ points, with short self-contained
proofs, and about Eulerian numbers. Section~\ref{sec:gauss} proves
Theorem~\ref{thm:main-gauss} and its corollaries, including the case of
several independent Gaussian walks. Section~\ref{sec:walks} proves
Theorem~\ref{thm:main-walk} and discusses bridges. Section~\ref{sec:faces}
proves Theorem~\ref{thm:main-faces} and computes the expected facet number.
Section~\ref{sec:asymptotics} contains the asymptotic results, and
Section~\ref{sec:concluding} lists open questions.

\section{Notation and preliminaries}\label{sec:prelim}

\subsection{Configurations and the dual vector}

Vectors in $\R^m$ are columns; $\langle\cdot,\cdot\rangle$ is the standard
inner product, $e_1,\dots,e_m$ the standard basis, and
$\ones=(1,\dots,1)^{T}$. For points $x_1,\dots,x_n\in\R^d$ we write
$X=(x_1\,|\,\dots\,|\,x_n)\in\R^{d\times n}$ for the matrix with columns
$x_i$, and
\[
\widehat X=\begin{pmatrix}X\\ \ones^{T}\end{pmatrix}\in\R^{(d+1)\times n}
\]
for the \emph{augmented matrix}. The points are in \emph{general position} if
every $\min(n,d+1)$ of them are affinely independent; for $n=d+2$ this means
that no $d+1$ of the points lie in a common affine hyperplane.

A pair $\{I,I^{c}\}$, $\emptyset\ne I\subsetneq\{1,\dots,n\}$, is a
\emph{Radon partition} of the points if
$\conv\{x_i\}_{i\in I}\cap\conv\{x_j\}_{j\in I^{c}}\ne\emptyset$.

For $n=d+2$ the kernel of $\widehat X$ carries all the information about the
Radon partition. The following lemma is essentially Radon's original argument
\cite{radon1921}; compare \cite[Section~2]{frick2024youdensdemonsylvestersproblem}.

\begin{lemma}[dual vector]\label{lem:dual}
Let $x_1,\dots,x_{d+2}\in\R^d$ be in general position. Then:
\begin{enumerate}
\item[\textup{(i)}] $\ker\widehat X$ is one-dimensional, and every nonzero
$G\in\ker\widehat X$ has all $d+2$ coordinates nonzero;
\item[\textup{(ii)}] for every nonzero $G\in\ker\widehat X$ the two sets
$I_{+}=\{i:G_i>0\}$ and $I_{-}=\{i:G_i<0\}$ are nonempty and
$\{I_{+},I_{-}\}$ is the unique Radon partition of the points.
\end{enumerate}
\end{lemma}

\begin{proof}
Since $\widehat X$ has $d+1$ rows and $d+2$ columns, $\ker\widehat X\ne\{0\}$.
Let $G\in\ker\widehat X$ be nonzero; the defining relations are
\begin{equation}\label{eq:dualrel}
\sum_{i=1}^{d+2}G_i x_i=0,\qquad \sum_{i=1}^{d+2}G_i=0 .
\end{equation}
If $G_j=0$ for some $j$, then \eqref{eq:dualrel} restricted to
$\{i:i\neq j\}$ is an affine dependence among the $d+1$ points
$\{x_i\}_{i\ne j}$; it is nontrivial, because if all coordinates $G_i$,
$i\neq j$, vanished as well we would get $G=0$. This contradicts general
position, so all coordinates of $G$ are nonzero. If
$G,G'\in\ker\widehat X$ were linearly independent, then
$G'-\frac{G'_1}{G_1}G$ would be a nonzero kernel vector with vanishing first
coordinate, which we just excluded; hence $\dim\ker\widehat X=1$. This proves
(i).

For (ii), note that $\sum_i G_i=0$ and $G\neq0$ force both signs to occur.
Put $c=\sum_{i\in I_{+}}G_i=-\sum_{j\in I_{-}}G_j>0$. Dividing
\eqref{eq:dualrel} by $c$ gives
\[
\sum_{i\in I_{+}}\frac{G_i}{c}\,x_i=\sum_{j\in I_{-}}\frac{-G_j}{c}\,x_j,
\]
where both coefficient families are positive and sum to $1$; hence the convex
hulls of $\{x_i\}_{i\in I_{+}}$ and $\{x_j\}_{j\in I_{-}}$ intersect and
$\{I_{+},I_{-}\}$ is a Radon partition. Conversely, if $\{J,J^{c}\}$ is any
Radon partition, a common point of the two hulls yields coefficients
$\lambda_i\ge0$, $\sum_{i\in J}\lambda_i=1$, and $\mu_j\ge0$,
$\sum_{j\in J^{c}}\mu_j=1$, with
$\sum_{i\in J}\lambda_i x_i=\sum_{j\in J^{c}}\mu_j x_j$. The vector $H$ with
$H_i=\lambda_i$ for $i\in J$ and $H_j=-\mu_j$ for $j\in J^{c}$ is a nonzero
element of $\ker\widehat X$, so $H=cG$ for some $c\ne0$ by (i); since all
coordinates of $G$ are nonzero, the sign classes of $H$ are exactly
$\{I_{+},I_{-}\}$, i.e.\ $\{J,J^{c}\}=\{I_{+},I_{-}\}$.
\end{proof}

\begin{definition}\label{def:dual}
For $d+2$ points in general position, any nonzero $G\in\ker\widehat X$ is
called a \emph{dual vector} of the configuration; it is unique up to a nonzero
scalar factor. We set
\[
\tau_x=\min\bigl(\#\{i:G_i>0\},\,\#\{i:G_i<0\}\bigr),
\]
which by Lemma~\ref{lem:dual} is the size of the smaller part of the Radon
partition and does not depend on the choice of $G$. Note
$1\le\tau_x\le\lfloor\frac{d+2}{2}\rfloor$, and $\tau_x\ge2$ if and only if
the points are in convex position.
\end{definition}

\begin{remark}
The dual vector is the one-dimensional instance of \emph{Gale duality}, which
assigns to $n$ points in general position in $\R^d$ an $n$-point
configuration in $\R^{n-d-1}$, the rows of a matrix whose columns span
$\ker\widehat X$; Radon partitions of the primal configuration correspond to
linear separations of the dual one. See
\cite[Section~5.6]{matousek02} and \cite[Lecture~6]{ziegler1995} for
systematic treatments. For $n=d+2$ the dual points are real numbers
$G_1,\dots,G_{d+2}$, the only linear hyperplane of $\R^1$ is $\{0\}$, and the
two parts of the Radon partition are read off from the signs, as in
Lemma~\ref{lem:dual}.
\end{remark}

\subsection{Faces of the convex hull}

Let $C=\conv\{x_1,\dots,x_{d+2}\}$. A \emph{proper face} of the polytope $C$
is a set of the form $F=C\cap\{y:\varphi(y)=c\}$, where $\varphi$ is a linear
functional with $\varphi\le c$ on $C$, and $\emptyset\neq F\neq C$; the face
is an $m$-face if its affine hull has dimension $m$, and $f_m(C)$ denotes the
number of $m$-faces. Facets are the $(d-1)$-faces. We refer to
\cite{ziegler1995} for this standard terminology. The next lemma is the
$n=d+2$ case of the standard dictionary between faces and Gale duals; we
include the short proof for completeness.

\begin{lemma}[face dictionary]\label{lem:faces}
Let $x_1,\dots,x_{d+2}$ be in general position with dual vector $G$, and let
$\emptyset\ne I\subsetneq\{1,\dots,d+2\}$. Then $I$ is the index set
$\{i: x_i\in F\}$ of a proper face $F$ of $C$ if and only if the family
$\{G_j\}_{j\notin I}$ contains both a positive and a negative number. In that
case $F=\conv\{x_i\}_{i\in I}$ is a face of dimension $\lvert I\rvert-1$.
\end{lemma}

\begin{proof}
By Lemma~\ref{lem:dual}(i), $\rank\widehat X=d+1$, so the row space
$\mathcal R$ of $\widehat X$ is the orthogonal complement of $G$ in
$\R^{d+2}$. Moreover $t\in\mathcal R$ if and only if there are $u\in\R^d$ and
$\beta\in\R$ with $t_i=\langle u,x_i\rangle+\beta$ for all $i$; that is,
$\mathcal R$ is the space of evaluations of affine functionals at the
configuration.

Suppose $F$ is a proper face with index set $I$, cut out by
$\varphi=\langle u,\cdot\rangle\le c$. Then $t_i=\langle u,x_i\rangle-c$
defines $t\in\mathcal R$ with $t_i=0$ for $i\in I$ and $t_j<0$ for
$j\notin I$ (if $t_j=0$ then $x_j\in C\cap\{\varphi=c\}=F$, contradiction).
From $\langle t,G\rangle=0$ we get
$\sum_{j\notin I}(-t_j)G_j=0$ with all weights $-t_j>0$, which is impossible
when the $G_j$, $j\notin I$, all have the same (nonzero) sign. Hence both
signs occur.

Conversely, suppose both signs occur among $\{G_j\}_{j\notin I}$. Set
$p=\#\{j\notin I:G_j>0\}$ and $q=\#\{j\notin I:G_j<0\}$, and define
$s_j=\frac{1}{pG_j}$ if $G_j>0$ and $s_j=\frac{1}{q\lvert G_j\rvert}$ if
$G_j<0$ $(j\notin I)$; then $s_j>0$ and
$\sum_{j\notin I}s_jG_j=1-1=0$. The vector $t$ with $t_i=0$ ($i\in I$) and
$t_j=-s_j$ ($j\notin I$) satisfies $\langle t,G\rangle=0$, hence
$t\in\mathcal R$, so $t_i=\langle u,x_i\rangle+\beta$ for some affine
functional. This functional is $\le0$ at every $x_i$, vanishes exactly for
$i\in I$, and thus exhibits $F=C\cap\{\langle u,\cdot\rangle+\beta=0\}$ as a
proper face with index set $I$ (it is proper because $I^{c}\neq\emptyset$).
Finally, since $\lvert I^{c}\rvert\ge2$, we have $\lvert I\rvert\le d$, so the
points $\{x_i\}_{i\in I}$ are affinely independent by general position:
$F=\conv\{x_i\}_{i\in I}$ has dimension $\lvert I\rvert-1$, and every face
arises this way from its index set.
\end{proof}

\begin{corollary}[face vector]\label{cor:fvector}
Let $x_1,\dots,x_{d+2}$ be in general position and suppose the sign classes of
a dual vector have sizes $k$ and $d+2-k$, i.e.\ $\tau_x=\min(k,d+2-k)$. Then
for every $0\le m\le d-1$,
\[
f_m(C)=\binom{d+2}{m+1}-\binom{d+2-k}{d+1-m}-\binom{k}{d+1-m}
=\varphi_m(k).
\]
In particular $f_{d-1}(C)=k(d+2-k)$, and $f_0(C)=d+2$ if $k\ge2$ while
$f_0(C)=d+1$ if $k=1$.
\end{corollary}

\begin{proof}
By Lemma~\ref{lem:faces} and general position, $m$-faces of $C$ correspond
bijectively to sets $I$ of size $m+1$ whose complement (of size $d+1-m$)
carries both signs. Among all $\binom{d+2}{m+1}$ sets of size $m+1$ we must
discard those whose complement lies entirely in the positive class (there are
$\binom{d+2-k}{d+1-m}$ of these, choosing the complement inside the
$d+2-k$ positive indices) or entirely in the negative class
($\binom{k}{d+1-m}$ of them). This gives the formula, which is symmetric in
$k\leftrightarrow d+2-k$. For $m=d-1$,
\[
\binom{d+2}{2}-\binom{d+2-k}{2}-\binom{k}{2}=k(d+2-k)
\]
by a direct computation, and the value of $f_0$ follows since
$\binom{d+2-k}{d+1}=0$ for $k\ge2$ and $\binom{d+1}{d+1}=1$ for $k=1$.
\end{proof}

For $k=1$ Corollary~\ref{cor:fvector} returns the face numbers
$\varphi_m(1)=\binom{d+1}{m+1}$ of a $d$-simplex, as it must: one point lies
in the interior of the hull of the other $d+1$.

\subsection{Eulerian numbers}

A permutation $\pi$ of $\{1,\dots,n\}$ has an \emph{ascent} at position
$j\in\{1,\dots,n-1\}$ if $\pi(j)<\pi(j+1)$. The \emph{Eulerian number}
$A(n,j)$ is the number of permutations of $\{1,\dots,n\}$ with exactly $j$
ascents, $0\le j\le n-1$; see \cite[Section~1.4]{stanley2012}. We use the
classical facts
\begin{equation}\label{eq:eulerian-basic}
\sum_{j=0}^{n-1}A(n,j)=n!,\qquad A(n,j)=A(n,n-1-j),\qquad A(n,0)=1,
\end{equation}
and the explicit formula
\begin{equation}\label{eq:worpitzky}
A(n,j)=\sum_{i=0}^{j}(-1)^{i}\binom{n+1}{i}(j+1-i)^{n}.
\end{equation}

\section{Linear images of Gaussian samples}\label{sec:gauss}

Throughout this section $X_1,\dots,X_{d+2}$ are independent standard Gaussian
points in $\R^d$, $X$ is the $d\times(d+2)$ matrix with columns $X_i$, and
$X^1,\dots,X^d\in\R^{d+2}$ denote the \emph{rows} of $X$, which are
independent standard Gaussian vectors in $\R^{d+2}$. We fix
$A\in\GL_{d+2}(\R)$ and set $S=XA$; the columns $S_1,\dots,S_{d+2}$ of $S$
are the points of interest. As in Theorem~\ref{thm:main-gauss},
\[
w=(A^{-1})^{T}\ones\neq0,\qquad
P_w=I-\frac{ww^{T}}{\lvert w\rvert^2},\qquad
\Sigma_A=A^{-1}P_w(A^{-1})^{T} .
\]

The elementary but crucial observation is how dual vectors transform under
right multiplication of the configuration matrix.

\begin{lemma}\label{lem:transform}
Let $X\in\R^{d\times(d+2)}$ be arbitrary, $A\in\GL_{d+2}(\R)$ and $S=XA$.
If $G\in\R^{d+2}$ satisfies
\[
XG=0,\qquad \langle w,G\rangle=0,\qquad G\neq0,
\]
then $G^{S}=A^{-1}G$ satisfies $\widehat S\,G^{S}=0$ and $G^{S}\neq0$. In
particular, if the columns of $S$ are in general position, then $G^{S}$ is a
dual vector of $(S_1,\dots,S_{d+2})$.
\end{lemma}

\begin{proof}
$S\,G^{S}=XAA^{-1}G=XG=0$, and
$\ones^{T}G^{S}=\ones^{T}A^{-1}G=\langle(A^{-1})^{T}\ones,\,G\rangle
=\langle w,G\rangle=0$. Invertibility of $A$ gives $G^S\ne0$.
\end{proof}

\begin{proof}[Proof of Theorem~\ref{thm:main-gauss}]
\emph{Step 1: general position.} The map $X\mapsto XA$ is a linear bijection
of $\R^{d\times(d+2)}$, so $S$ has a (Gaussian) density on
$\R^{d\times(d+2)}$. For a fixed set $J$ of $d+1$ indices, the points
$\{S_j\}_{j\in J}$ are affinely dependent exactly when the corresponding
$(d+1)\times(d+1)$ minor of $\widehat S$ vanishes; this is a nontrivial
polynomial condition in the entries of $S$ (configurations in general
position exist), hence defines a Lebesgue null set. Taking the union over the
finitely many $J$ shows that $S_1,\dots,S_{d+2}$ are in general position
almost surely.

\emph{Step 2: construction of $G$.} Let $H=w^{\perp}\subset\R^{d+2}$, a
$(d+1)$-dimensional subspace, and let $Y^i=P_wX^i$, $1\le i\le d$, be the
orthogonal projections of the rows of $X$ onto $H$. The $Y^i$ are independent
$\mathcal N(0,P_w)$ vectors, i.e.\ independent standard Gaussians on $H$, and
they are almost surely linearly independent. For $u\in H$ we have
\begin{equation}\label{eq:proj-inner}
\langle X^i,u\rangle=\langle Y^i,u\rangle+\langle X^i-Y^i,u\rangle
=\langle Y^i,u\rangle,
\end{equation}
because $X^i-Y^i\in\Span(w)\perp H$. Let $\widehat w=w/\lvert w\rvert$ and
define $c\in\R^{d+2}$ as the generalized cross product of
$(Y^1,\dots,Y^d,\widehat w)$, i.e.\ the unique vector with
\[
\langle c,z\rangle=\det\bigl(z\,\big|\,Y^1\,\big|\,\cdots\,\big|\,Y^d\,
\big|\,\widehat w\bigr)\qquad\text{for all } z\in\R^{d+2}.
\]
Then $c\perp Y^i$ for all $i$, $c\perp w$, and $c\neq0$ almost surely (the
arguments are almost surely linearly independent). Set $v=c/\lvert c\rvert$.
On an enlarged probability space choose, independently of $X$, a uniform
random sign $\varepsilon\in\{\pm1\}$ and a radius $\rho\ge0$ with
$\rho^2\sim\chi^2_{d+1}$, and define
\[
G=\rho\,\varepsilon\,v .
\]

\emph{Step 3: the law of $G$ is $\mathcal N(0,P_w)$.} Let $\mu$ be the law of
$\varepsilon v$ on the unit sphere $\mathbb S(H)$ of $H$. Let
$U\in O(d+2)$ fix $w$; then $U$ preserves $H$, and
$(UY^1,\dots,UY^d)\eqd(Y^1,\dots,Y^d)$ because
$U P_w U^{T}=P_{Uw}=P_w$. Multilinearity of the determinant gives
$c(UY^1,\dots,UY^d,\widehat w)=\det(U)\,U\,c(Y^1,\dots,Y^d,\widehat w)$, so
$v$ computed from the rotated data equals $\det(U)\,Uv$, and since
$\varepsilon$ is an independent symmetric sign,
\[
\mu=\operatorname{law}\bigl(\varepsilon\,v(UY)\bigr)
=\operatorname{law}\bigl(\det(U)\,\varepsilon\,Uv(Y)\bigr)
=\operatorname{law}\bigl(\varepsilon\,Uv(Y)\bigr)=U_{*}\mu .
\]
Thus $\mu$ is invariant under the full stabilizer of $w$ in $O(d+2)$, which
acts transitively on $\mathbb S(H)$; hence $\mu$ is the uniform distribution
on $\mathbb S(H)$. By the polar decomposition of the standard Gaussian on the
$(d+1)$-dimensional space $H$, the vector $G=\rho\varepsilon v$ with
independent $\rho\sim\chi_{d+1}$ has law $\mathcal N(0,P_w)$ (as a degenerate
Gaussian on $\R^{d+2}$ supported on $H$).

\emph{Step 4: conclusion.} By construction $G\in H$, so
$\langle w,G\rangle=0$, and $\langle X^i,G\rangle=\langle Y^i,G\rangle=0$ by
\eqref{eq:proj-inner}, i.e.\ $XG=0$; moreover $G\neq0$ a.s. By
Lemma~\ref{lem:transform} and Step~1, $G^{S}=A^{-1}G$ is almost surely a dual
vector of $(S_1,\dots,S_{d+2})$, and as a linear image of a centered Gaussian
vector it is Gaussian with covariance
\[
\operatorname{Cov}(G^S)=A^{-1}P_w(A^{-1})^{T}=\Sigma_A .
\]

It remains to derive the probabilities. Let $\eta\sim\mathcal N(0,\Sigma_A)$;
we may take $\eta=G^{S}$. No coordinate of $\eta$ is degenerate: if
$e_j^{T}\Sigma_A e_j=0$ then $P_w(A^{-1})^{T}e_j=0$, i.e.\
$(A^{-1})^{T}e_j\in\Span(w)=\Span\bigl((A^{-1})^{T}\ones\bigr)$, which would
give $e_j\in\Span(\ones)$, a contradiction; thus almost surely all
coordinates of $\eta$ are nonzero. Since $\eta$ is centered Gaussian,
$\eta\eqd-\eta$, whence
\[
\P(\eta\ \text{has exactly $k$ positive coordinates})
=\P(\eta\ \text{has exactly $d+2-k$ positive coordinates}).
\]
By Lemma~\ref{lem:dual}, $\tau_S=k$ if and only if $\eta=G^S$ has exactly $k$
or exactly $d+2-k$ positive coordinates. For $k<\frac{d+2}{2}$ these two
events are disjoint and have equal probability; for $k=\frac{d+2}{2}$ (which
requires $d$ even) they coincide. The stated formulas follow.
\end{proof}

\begin{remark}\label{rem:sanity}
The matrix $\Sigma_A$ satisfies $\Sigma_A\ones=A^{-1}P_ww=0$, as it must:
every dual vector has coordinate sum zero. For $A=I$ we get
$\Sigma_I=I-\frac{1}{d+2}\ones\ones^{T}$, the covariance matrix of the
centered sample $(Z_1-\bar Z,\dots,Z_{d+2}-\bar Z)$ of i.i.d.\ standard
Gaussians; counting positive coordinates of this vector is precisely Youden's
demon problem, and Theorem~\ref{thm:fnp} follows. Thus
Theorem~\ref{thm:main-gauss} may be viewed as an extension of the coupling of
\cite[Lemma~9]{frick2024youdensdemonsylvestersproblem} from $A=I$ to
arbitrary $A\in\GL_{d+2}(\R)$.
\end{remark}

\begin{remark}
Since $\tau_S$ is determined by the sign pattern of $G^S$, and sign patterns
are scale invariant, the specific choice of the radius $\rho\sim\chi_{d+1}$
is immaterial for the Sylvester-Radon problem; it is needed only to make the
law of $G^{S}$ exactly Gaussian. Note also that the Gaussian
$\mathcal N(0,\Sigma_A)$ is supported on the hyperplane $\ones^{\perp}$.
\end{remark}

\subsection{Several independent Gaussian random walks}

Let $r\ge1$ and let $n_1,\dots,n_r\ge1$ satisfy $n_1+\dots+n_r=d+2$. Consider
$r$ independent Gaussian random walks in $\R^d$,
\[
S^{(j)}_i=\xi^{(j)}_1+\dots+\xi^{(j)}_i,\qquad 1\le i\le n_j,\ 1\le j\le r,
\]
whose steps $\xi^{(j)}_i$ are independent standard Gaussian vectors. The
$d+2$ points $\{S^{(j)}_i\}$ form a configuration of the type covered by
Theorem~\ref{thm:main-gauss}: writing the steps as the columns of $X$ (in the
order $\xi^{(1)}_1,\dots,\xi^{(1)}_{n_1},\xi^{(2)}_1,\dots,\xi^{(r)}_{n_r}$),
we have $S=XA$ with $A=\operatorname{diag}(W_{n_1},\dots,W_{n_r})$
block-diagonal, where $W_n$ is the $n\times n$ upper triangular matrix of
ones, $(W_n)_{ij}=\mathbf 1_{\{i\le j\}}$. Indeed, within each block,
multiplication by $W_{n_j}$ replaces the steps by their partial sums.

\begin{proposition}\label{prop:multiwalk}
In the situation above, let $Z_1,\dots,Z_r$ and
$\zeta^{(j)}_i$ \textup{(}$1\le j\le r$, $2\le i\le n_j$\textup{)} be
independent standard Gaussian random variables, and let
$\bar Z=\frac1r(Z_1+\dots+Z_r)$. Define $V\in\R^{d+2}$ as the concatenation,
over $j=1,\dots,r$, of the $n_j$-tuples
\[
\Bigl((Z_j-\bar Z)-\zeta^{(j)}_2,\ \ \zeta^{(j)}_2-\zeta^{(j)}_3,\ \dots,\
\zeta^{(j)}_{n_j-1}-\zeta^{(j)}_{n_j},\ \ \zeta^{(j)}_{n_j}\Bigr),
\]
where the tuple degenerates to the single entry $Z_j-\bar Z$ when $n_j=1$.
Then $V$ has the law $\mathcal N(0,\Sigma_A)$ of a dual vector of the
configuration $\{S^{(j)}_i\}$, and consequently, for
$1\le k<\frac{d+2}{2}$,
\[
\P\bigl(\tau_S=k\bigr)
=2\,\P\bigl(V\ \text{has exactly $k$ positive coordinates}\bigr),
\]
with the factor $2$ omitted when $d$ is even and $k=\frac{d+2}{2}$.
\end{proposition}

\begin{proof}
We apply Theorem~\ref{thm:main-gauss} with
$A=\operatorname{diag}(W_{n_1},\dots,W_{n_r})$ and compute $\Sigma_A$
explicitly. First, $(W_n^{-1})^{T}$ is lower bidiagonal with $1$ on the
diagonal and $-1$ on the subdiagonal, so $(W_n^{T})^{-1}\ones=e_1\in\R^{n}$.
Hence $w=(A^{-1})^{T}\ones=\sum_{j=1}^{r}e_{b_j}$, where
$b_j=n_1+\dots+n_{j-1}+1$ is the first index of block $j$, and
$\lvert w\rvert^2=r$.

Let $G\sim\mathcal N(0,P_w)$. Since $P_w$ acts as the identity on
coordinates outside $B=\{b_1,\dots,b_r\}$ and as the centering projection
$I_r-\frac1rJ_r$ on the coordinates in $B$ (here $J_r$ is the all-ones
$r\times r$ matrix), the vector $G$ can be realized as follows: the
coordinates $(G_{b_1},\dots,G_{b_r})=(Z_1-\bar Z,\dots,Z_r-\bar Z)$, and all
remaining coordinates are independent standard Gaussians
$\zeta^{(j)}_i$ ($2\le i\le n_j$), independent of $(Z_1,\dots,Z_r)$.

Finally, $G^{S}=A^{-1}G$ acts blockwise as $W_{n_j}^{-1}$, which is upper
bidiagonal with $1$ on the diagonal and $-1$ on the superdiagonal: block $j$
of $G^{S}$ equals
\[
\bigl(G_{b_j}-G_{b_j+1},\ G_{b_j+1}-G_{b_j+2},\ \dots,\
G_{b_j+n_j-2}-G_{b_j+n_j-1},\ G_{b_j+n_j-1}\bigr),
\]
which is exactly the $j$-th tuple in the definition of $V$. The probability
statement follows from Theorem~\ref{thm:main-gauss}.
\end{proof}

\begin{remark}\label{rem:interpolation}
Proposition~\ref{prop:multiwalk} interpolates between the two extreme cases.
For $r=d+2$ (all walks of length one) the configuration is an i.i.d.\
Gaussian sample and $V=(Z_1-\bar Z,\dots,Z_{d+2}-\bar Z)$: this is
Theorem~\ref{thm:fnp}. For $r=1$ (a single walk with $d+2$ points),
$Z_1-\bar Z=0$ and
\[
V=\bigl(-\zeta_2,\ \zeta_2-\zeta_3,\ \dots,\ \zeta_{d+1}-\zeta_{d+2},\
\zeta_{d+2}\bigr)
\]
with $\zeta_2,\dots,\zeta_{d+2}$ i.i.d.\ standard Gaussians. In
Section~\ref{sec:walks} we will see that the resulting sign-pattern
probabilities admit a closed combinatorial formula, and in fact one that is
completely independent of the Gaussian assumption. For $1<r<d+2$ the
computation of the corresponding orthant probabilities in closed form appears
to be open; see Section~\ref{sec:concluding}.
\end{remark}

\section{Random walks with exchangeable increments}\label{sec:walks}

In this section $X_1,\dots,X_{d+2}$ are exchangeable random vectors in
$\R^d$, viewed as the increments of the walk
\[
S_i=X_1+\dots+X_i,\qquad 1\le i\le d+2,
\]
and we assume condition (GP) of Theorem~\ref{thm:main-walk}: almost surely
the points $S_1,\dots,S_{d+2}$ are in general position. As before, $X$ and
$S=XW$ denote the matrices with columns $X_i$ and $S_i$, where
$W=W_{d+2}$ is the upper triangular matrix of ones.

We first record that for independent increments, (GP) reduces to the
hyperplane condition of \cite{panzo2024sylvestersproblemrandomwalks}:
\begin{itemize}
\item[\textup{(Hy)}] $\P(X_i\in\mathcal H)=0$ for every $i$ and every affine
hyperplane $\mathcal H\subset\R^d$.
\end{itemize}

\begin{lemma}\label{lem:hy-gp}
If the increments $X_1,\dots,X_{d+2}$ are independent and satisfy
\textup{(Hy)}, then \textup{(GP)} holds. In particular,
Theorem~\ref{thm:main-walk} applies to every random walk with i.i.d.\
increments satisfying \textup{(Hy)}.
\end{lemma}

\begin{proof}
Fix $d+1$ indices $1\le i_0<i_1<\dots<i_d\le d+2$. The points
$S_{i_0},\dots,S_{i_d}$ are affinely dependent if and only if the $d$
consecutive differences $T_m=S_{i_m}-S_{i_{m-1}}$, $1\le m\le d$, are
linearly dependent, i.e.\ if $T_m\in\Span(T_1,\dots,T_{m-1})$ for some $m$.
Each $T_m$ is the sum of the increments $X_l$, $i_{m-1}<l\le i_m$, so
$T_1,\dots,T_d$ are independent, and each satisfies (Hy) (a sum of
independent vectors, one of which satisfies (Hy), again gives zero mass to
every affine hyperplane, by conditioning on the remaining summands).
Conditioning on $T_1,\dots,T_{m-1}$, the subspace
$V=\Span(T_1,\dots,T_{m-1})$ is a fixed proper subspace of $\R^d$, hence
contained in a hyperplane, and $\P(T_m\in V\mid T_1,\dots,T_{m-1})=0$ by
(Hy). Summing over $m$ and over the finitely many index sets gives (GP).
This argument is the one used in
\cite[Proposition~2.5]{convhulls}; compare
\cite[Remark~3]{panzo2024sylvestersproblemrandomwalks}.
\end{proof}

\subsection{The circular representation of the dual vector}

By (GP) and Lemma~\ref{lem:dual}, almost surely the configuration
$(S_1,\dots,S_{d+2})$ has a dual vector $g$, unique up to scale, with all
coordinates nonzero. The key device of this section is a change of variables
that places the information carried by $g$ on a circle.

\begin{lemma}[circular representation]\label{lem:circle}
Assume $S_1,\dots,S_{d+2}$ are in general position and let $g$ be a dual
vector. Define $G=Wg$, i.e.
\[
G_i=\sum_{m=i}^{d+2}g_m,\qquad 1\le i\le d+2 .
\]
Then:
\begin{enumerate}
\item[\textup{(i)}] $G_1=0$, $XG=0$, and the solution space of these two
linear conditions is the line $\R G$; conversely $g=W^{-1}G$, i.e.\ with the
cyclic convention $G_{d+3}=G_1=0$,
\[
g_i=G_i-G_{i+1},\qquad 1\le i\le d+2 .
\]
\item[\textup{(ii)}] With $N_{-}=\#\{i:g_i<0\}$ and $N_{+}=\#\{i:g_i>0\}$,
\[
N_{-}=\#\{i\in\{1,\dots,d+2\}:\,G_i<G_{i+1}\},\qquad
N_{+}=\#\{i\in\{1,\dots,d+2\}:\,G_i>G_{i+1}\};
\]
that is, reading the numbers $G_1=0,G_2,\dots,G_{d+2}$ around a circle,
$N_{-}$ is the number of cyclic ascents and $N_{+}$ the number of cyclic
descents. Both are $\ge1$, and $\tau_S=\min(N_+,N_-)$.
\end{enumerate}
\end{lemma}

\begin{proof}
(i) $G_1=\sum_m g_m=0$ is the ones-row relation $\ones^{T}g=0$, and
$XG=XWg=Sg=0$. The map $G\mapsto W^{-1}G$ is a linear bijection from
$\{G:XG=0,\ G_1=0\}$ onto
$\ker\widehat S$: indeed $S(W^{-1}G)=XG$ and
$\ones^{T}W^{-1}G=\bigl((W^{-1})^{T}\ones\bigr)^{T}G=e_1^{T}G=G_1$, because
$(W^{T})^{-1}\ones=e_1$. Since $\ker\widehat S$ is one-dimensional
(Lemma~\ref{lem:dual}), so is the solution space, and it contains $G$. The
inversion formula is the bidiagonal structure of $W^{-1}$ noted in the proof
of Proposition~\ref{prop:multiwalk}, together with $G_{d+3}=G_1=0$ for the
last coordinate $g_{d+2}=G_{d+2}$.

(ii) Immediate from $g_i=G_i-G_{i+1}$: a negative coordinate of $g$ is a
cyclic ascent of the sequence $(G_1,\dots,G_{d+2})$ and a positive one is a
cyclic descent. All $g_i$ are nonzero, so $N_++N_-=d+2$; since the cyclic
sequence returns to its starting value, it must ascend at least once and
descend at least once. The formula for $\tau_S$ is
Definition~\ref{def:dual}.
\end{proof}

\begin{figure}[ht]
\centering
\begin{tikzpicture}[scale=1.5]
\draw[thick] (0,0) circle (1);
\foreach \ang/\lab/\pos in
{90/{G_1=0}/above, 38/{G_2}/right, -14/{G_3}/right,
-66/{G_4}/below, -118/{\cdots}/below, -170/{G_{d+1}}/left,
138/{G_{d+2}}/left}
{\fill (\ang:1) circle (1.4pt);
\node[\pos] at (\ang:1.12) {$\lab$};}
\foreach \angA/\angB in {90/38, 38/-14, -14/-66, -66/-118, -118/-170,
-170/-222, -222/-270}
{\draw[-stealth, shorten >=5pt, shorten <=5pt]
(\angA:0.85) arc (\angA:\angB:0.85);}
\end{tikzpicture}
\caption{The circular representation. The coordinates of the dual vector of
the walk are the cyclic differences $g_i=G_i-G_{i+1}$; the number of negative
coordinates of $g$ equals the number of cyclic ascents of
$(0,G_2,\dots,G_{d+2})$.}
\label{fig:circle}
\end{figure}
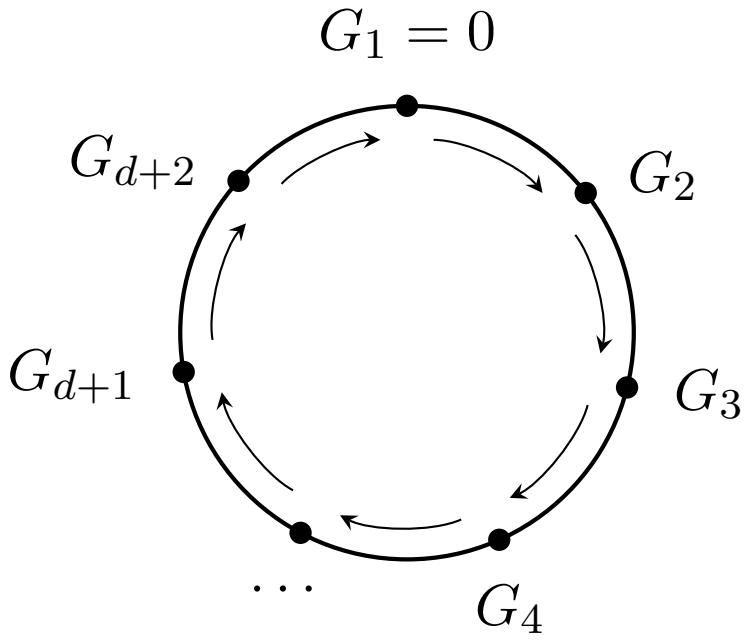

\subsection{Absence of ties}

The counting argument below requires the values $0,G_2,\dots,G_{d+2}$ to be
pairwise distinct. This is \emph{not} a consequence of general position
alone: for instance, four points forming a trapezoid in $\R^2$ are in general
position, yet exhibit the tie $G_2=G_4$ in a suitable labeling. It is the
exchangeability of the increments that excludes ties almost surely. We state
this as a separate lemma because it is precisely the point where the
distributional assumption enters.

\begin{lemma}[no ties]\label{lem:noties}
Under exchangeability and \textup{(GP)}, the numbers
$G_1=0,G_2,\dots,G_{d+2}$ of Lemma~\ref{lem:circle} are almost surely
pairwise distinct. \textup{(}The event is scale invariant, hence independent
of the choice of the dual vector $g$.\textup{)}
\end{lemma}

\begin{proof}
Since $G_i-G_j=\sum_{m=i}^{j-1}g_m$ for $1\le i<j\le d+2$, a tie occurs if
and only if some \emph{interval sum} of the dual vector vanishes:
$\langle c,g\rangle=0$ with $c=\sum_{m=i}^{j-1}e_m$, where
$[i,j-1]\subsetneq[1,d+2]$ is a nonempty proper subinterval. (Ties with
$G_1=0$ correspond to $i=1$.)

\emph{Step 1: geometric description of a tie.} By Lemma~\ref{lem:dual}(i),
$\ker\widehat S=\R g$ and hence
$g^{\perp}=\operatorname{row}\widehat S$, the space of evaluations of affine
functionals at the points. Thus $\langle c,g\rangle=0$ if and only if there
are $u\in\R^d$, $\beta\in\R$ with
\[
\langle u,S_m\rangle+\beta=c_m\in\{0,1\}\qquad(1\le m\le d+2),
\]
and $u\neq0$ because $c$ is not constant. Taking consecutive differences,
$\langle u,X_m\rangle=c_m-c_{m-1}$ for $2\le m\le d+2$. Since $c$ is the
indicator of the interval $[i,j-1]$, the difference $c_m-c_{m-1}$ vanishes
for all $m\in\{2,\dots,d+2\}$ except at the (at most two) boundary indices of
the interval. We conclude:
\begin{itemize}
\item if $2\le i<j\le d+2$: there is $u\ne0$ with $\langle u,X_m\rangle=0$
for all $m\in\{2,\dots,d+2\}\setminus\{i,j\}$ and
$\langle u,X_i\rangle=-\langle u,X_j\rangle$; in particular $u$ is
orthogonal to each member of the $d$-element family
\[
\mathcal T_{ij}=\{X_m:\ m\in\{2,\dots,d+2\}\setminus\{i,j\}\}
\cup\{X_i+X_j\},
\]
so $\mathcal T_{ij}$ is linearly dependent;
\item if $i=1<j\le d+2$: there is $u\neq0$ orthogonal to each member of the
$d$-element family
$\mathcal Z_{j}=\{X_m:\ m\in\{2,\dots,d+2\}\setminus\{j\}\}$, so
$\mathcal Z_{j}$ is linearly dependent.
\end{itemize}

\emph{Step 2: comparison families from \textup{(GP)}.} For
$1\le l\le d+2$, the $d+1$ points $\{S_m\}_{m\neq l}$ are affinely
independent if and only if the family of their consecutive differences
\[
\mathcal F_{l}
=\{X_2,\ \dots,\ X_{l-1},\ \ X_l+X_{l+1},\ \ X_{l+2},\ \dots,\ X_{d+2}\}
\qquad(2\le l\le d+1)
\]
is linearly independent, with the boundary conventions
$\mathcal F_{1}=\{X_3,\dots,X_{d+2}\}$ and
$\mathcal F_{d+2}=\{X_2,\dots,X_{d+1}\}$. Hence (GP) says precisely that
each of the $d$-element families $\mathcal F_1,\dots,\mathcal F_{d+2}$ is
almost surely linearly independent.

\emph{Step 3: exchangeability.} The family $\mathcal T_{ij}$ consists of
$d-1$ singleton increments and one sum of two increments, with one increment
($X_1$) unused; the family $\mathcal F_2=\{X_2+X_3,X_4,\dots,X_{d+2}\}$ has
exactly the same index pattern. Choosing a permutation
$\pi\in\Sym(d+2)$ with $\pi(\{i,j\})=\{2,3\}$ and
$\pi\bigl(\{2,\dots,d+2\}\setminus\{i,j\}\bigr)=\{4,\dots,d+2\}$, the
exchangeability of $(X_1,\dots,X_{d+2})$ gives
\[
\P(\mathcal T_{ij}\ \text{linearly dependent})
=\P(\mathcal F_{2}\ \text{linearly dependent})=0 .
\]
Similarly $\mathcal Z_j$ consists of $d$ singletons with two unused indices,
matching the pattern of $\mathcal F_1$, so
$\P(\mathcal Z_j\ \text{linearly dependent})
=\P(\mathcal F_1\ \text{linearly dependent})=0$. Taking the union over the
finitely many intervals completes the proof.
\end{proof}

\subsection{Cyclic ascents and Eulerian numbers}

\begin{lemma}[cyclic Eulerian count]\label{lem:cyclic}
Let $v_1,v_2,\dots,v_{d+2}$ be pairwise distinct real numbers. For a
permutation $\sigma$ of $\{2,\dots,d+2\}$ consider the circular sequence
$(v_1,v_{\sigma(2)},\dots,v_{\sigma(d+2)})$, read cyclically, and let
$N(\sigma)$ denote its number of cyclic ascents. Then for every
$1\le j\le d+1$,
\[
\#\{\sigma:\ N(\sigma)=j\}=A(d+1,\,j-1).
\]
\end{lemma}

\begin{proof}
Consider all $(d+2)!$ ways to place the $d+2$ distinct values on $d+2$
labeled positions arranged on a circle. The cyclic rotation group of order
$d+2$ acts freely on the placements and preserves the number of cyclic
ascents; each orbit contains exactly one placement with the value $v_1$ at
position $1$, and exactly one placement with the minimal value at position
$1$. Hence $\#\{\sigma:N(\sigma)=j\}$ equals the number of placements having
the minimal value at position $1$ and exactly $j$ cyclic ascents.
If the minimum $m$ occupies position $1$ and the remaining values form the
linear word $z_1,\dots,z_{d+1}$, the cyclic step $m\to z_1$ is always an
ascent and the step $z_{d+1}\to m$ is always a descent, so the number of
cyclic ascents equals $1$ plus the number of linear ascents of
$(z_1,\dots,z_{d+1})$. The number of orderings of $d+1$ distinct values with
exactly $j-1$ linear ascents is $A(d+1,j-1)$.
\end{proof}

Note that the count does not depend on the actual values $v_1,\dots,v_{d+2}$,
only on their distinctness, and that position $1$ may be occupied by an
arbitrary distinguished value (in our application, $v_1=0$, which need not be
the minimum).

\subsection{Proof of Theorem~\ref{thm:main-walk} and first consequences}

\begin{proof}[Proof of Theorem~\ref{thm:main-walk}]
Throughout, fix the canonical measurable choice of the dual vector: let
$g=g(S)$ be the generalized cross product of the $d+1$ rows of
$\widehat S$, i.e.\ $\langle g,z\rangle
=\det\binom{z^{T}}{\widehat S}$ for $z\in\R^{d+2}$, which is a nonzero
element of $\ker\widehat S$ whenever the configuration is in general
position; and let $G=Wg$ be its circular representation. For a permutation
$\sigma\in\Sym(d+2)$ with $\sigma(1)=1$, let
$S^{\sigma}$ denote the walk built from the permuted increments
$(X_{\sigma(1)},\dots,X_{\sigma(d+2)})$, that is,
$S^{\sigma}_i=X_{\sigma(1)}+\dots+X_{\sigma(i)}$.

\emph{Step 1: the permuted walks are almost surely nondegenerate.} Since
$(X_{\sigma(1)},\dots,X_{\sigma(d+2)})\eqd(X_1,\dots,X_{d+2})$, the walk
$S^{\sigma}$ satisfies (GP) as well. Let $\Omega_0$ be the almost sure event
on which all the walks $S^{\sigma}$, $\sigma(1)=1$, are in general position
and, in addition, the values $G_1=0,G_2,\dots,G_{d+2}$ are pairwise distinct
(Lemma~\ref{lem:noties}).

\emph{Step 2: permuting the increments permutes the circle.} Fix $\sigma$
with $\sigma(1)=1$ and work on $\Omega_0$. The vector
$G\circ\sigma=(G_{\sigma(1)},\dots,G_{\sigma(d+2)})$ satisfies
\[
\sum_{m}G_{\sigma(m)}X_{\sigma(m)}=\sum_{l}G_{l}X_{l}=0,
\qquad (G\circ\sigma)_1=G_{\sigma(1)}=G_1=0,
\]
where the first equation is $X G=0$ rewritten, i.e.\ $G\circ\sigma$ solves
the two linear conditions of Lemma~\ref{lem:circle}(i) for the permuted
increment matrix. By the uniqueness statement of that lemma, the circular
representation of \emph{any} dual vector of $S^{\sigma}$ is a nonzero
multiple of $G\circ\sigma$. Consequently, denoting by
$N(\sigma)$ the number of cyclic ascents of
$(0,G_{\sigma(2)},\dots,G_{\sigma(d+2)})$, Lemma~\ref{lem:circle}(ii) gives
\[
\tau_{S^{\sigma}}=\min\bigl(N(\sigma),\,d+2-N(\sigma)\bigr)
\]
(a negative multiple swaps cyclic ascents and descents, which leaves the
minimum unchanged).

\emph{Step 3: averaging over the stabilizer of $1$.} Fix
$1\le k\le\frac{d+2}{2}$. For every $\sigma$ with $\sigma(1)=1$ we have
$S^{\sigma}\eqd S$, hence $\P(\tau_{S^{\sigma}}=k)=\P(\tau_{S}=k)$, and
therefore
\[
\P(\tau_S=k)=\frac{1}{(d+1)!}\sum_{\sigma:\,\sigma(1)=1}
\P\bigl(\tau_{S^{\sigma}}=k\bigr)
=\frac{1}{(d+1)!}\,
\E\Bigl[\#\bigl\{\sigma:\ \sigma(1)=1,\ \tau_{S^{\sigma}}=k\bigr\}\Bigr].
\]
On $\Omega_0$ the values $0,G_2,\dots,G_{d+2}$ are pairwise distinct, so
Lemma~\ref{lem:cyclic} applies pointwise: for every $1\le j\le d+1$, exactly
$A(d+1,j-1)$ of the $(d+1)!$ permutations $\sigma$ satisfy $N(\sigma)=j$.
By Step~2, $\tau_{S^{\sigma}}=k$ if and only if
$N(\sigma)\in\{k,\,d+2-k\}$. If $k<\frac{d+2}{2}$, then using the symmetry
\eqref{eq:eulerian-basic},
\[
\#\{\sigma:\ \tau_{S^{\sigma}}=k\}
=A(d+1,k-1)+A(d+1,d+1-k)=2A(d+1,k-1)
\]
(note $A(d+1,d+1-k)=A(d+1,(d+1)-1-(d+1-k))=A(d+1,k-1)$), while if
$k=\frac{d+2}{2}$ the two values coincide and the count is $A(d+1,k-1)$.
Since the count is almost surely constant, the expectation equals this
constant, and the theorem follows.
\end{proof}

\begin{remark}\label{rem:normalization}
The theorem is stated for the points $S_1,\dots,S_{d+2}$; since $\tau$ is a
translation invariant function of the point set, the same conclusion holds
for the points $S_0=0,S_1,\dots,S_{d+1}$ of a walk with $d+1$ exchangeable
increments in the normalization of
\cite{panzo2024sylvestersproblemrandomwalks}: translating by $-S_1$ turns
one configuration into the other. In particular, for i.i.d.\ increments
satisfying \textup{(Hy)}, Lemma~\ref{lem:hy-gp} and the case $k=1$ recover
Theorem~1 of \cite{panzo2024sylvestersproblemrandomwalks}.
\end{remark}

\begin{remark}[Comparison with the method of Kabluchko and Panzo]
\label{rem:kp}
The proof just given is a self-contained argument based on Gale duality and
was obtained independently of \cite{kabluchkopanzo2026}. The proof of the
same statement in \cite{kabluchkopanzo2026} (stated there for combinatorial
types, cf.\ Remark~\ref{rem:types}, and in the normalization of
Remark~\ref{rem:normalization}) is quite different: there the distribution
is reconstructed from its ``moments'', the expected face numbers
$\E f_{\ell}$, which determine the type probabilities through a triangular
linear system and which are known for walks from
\cite[Theorem~1.2]{Expectednumberoffaces} in terms of Stirling numbers of the
first kind. Here, everything happens at the level of a single realization:
Gale duality turns the walk into the circular sequence of
Lemma~\ref{lem:circle}, exchangeability makes all cyclic arrangements equally
likely once ties are excluded, and the Eulerian numbers enter through the
elementary count of Lemma~\ref{lem:cyclic}. No expected face numbers are
used; the $n=d+2$ case of the formulas of \cite{Expectednumberoffaces} is a
corollary rather than an ingredient
(Corollary~\ref{cor:expected-facets}).
\end{remark}

\begin{corollary}[bridges]\label{cor:bridge}
Let $X_1,\dots,X_{d+2}$ be exchangeable random vectors with
$X_1+\dots+X_{d+2}=0$ almost surely, so that the walk is a bridge,
$S_{d+2}=0$, and assume \textup{(GP)}. Then the conclusion of
Theorem~\ref{thm:main-walk} holds verbatim; in particular the bridge points
are in convex position with probability $1-\frac{2}{(d+1)!}$, recovering
Theorem~2 of \cite{panzo2024sylvestersproblemrandomwalks}.
\end{corollary}

\begin{proof}
Theorem~\ref{thm:main-walk} uses only exchangeability and (GP); no
independence or nondegeneracy of individual increments is required, so the
bridge constraint is permitted.
\end{proof}

\begin{corollary}[convex position]\label{cor:convex}
Under the assumptions of Theorem~\ref{thm:main-walk} \textup{(}or of
Corollary~\ref{cor:bridge}\textup{)},
\[
\P\bigl(S_1,\dots,S_{d+2}\ \text{are in convex position}\bigr)
=1-\frac{2}{(d+1)!}.
\]
\end{corollary}

\begin{proof}
Convex position fails exactly when $\tau_S=1$, and since $1<\frac{d+2}{2}$
for every $d\ge1$, Theorem~\ref{thm:main-walk} gives
$\P(\tau_S=1)=\frac{2A(d+1,0)}{(d+1)!}=\frac{2}{(d+1)!}$. (For $d=1$ this
probability equals $1$: three distinct collinear points are never in convex
position.)
\end{proof}

\begin{example}\label{ex:small-d}
For $d=2$: four points of any planar walk with exchangeable increments in
general position form a convex quadrilateral with probability $2/3$ and a
triangle with one point inside with probability $1/3$. Curiously, $2/3$ is
also Sylvester's answer for four independent uniform points in a triangle,
while four i.i.d.\ standard Gaussian points are in convex position with the
different probability $\frac{6}{\pi}\arcsin\frac13\approx0.649$
\cite{maehara1978,blatter2008}. For $d=3$: five walk points are in convex
position with probability $\frac{11}{12}\approx0.917$, while for five
i.i.d.\ Gaussian points the probability is
$\frac12+\frac{5}{\pi}\arcsin\frac14\approx0.902$
\cite{davidsamplemean63,frick2024youdensdemonsylvestersproblem}. The full
distributions for small $d$ are:
\[
\begin{array}{c|cccc}
d\ \backslash\ k & 1 & 2 & 3 & 4\\ \hline
2 & 1/3 & 2/3 & & \\
3 & 1/12 & 11/12 & & \\
4 & 1/60 & 13/30 & 11/20 & \\
5 & 1/360 & 19/120 & 151/180 & \\
6 & 1/2520 & 1/21 & 397/840 & 151/315
\end{array}
\]
\end{example}

\section{The face vector of the convex hull of the walk}\label{sec:faces}

Gale duality converts the value of $\tau_S$ into the complete combinatorial
type of the convex hull, which upgrades Theorem~\ref{thm:main-walk} to a
statement about the whole face vector.

\begin{proof}[Proof of Theorem~\ref{thm:main-faces}]
Work on the almost sure event that $S_1,\dots,S_{d+2}$ are in general
position. If $\tau_S=k$, the sign classes of the dual vector have sizes $k$
and $d+2-k$, and Corollary~\ref{cor:fvector} yields
$f_m(C)=\varphi_m(k)$ for all $0\le m\le d-1$; this proves the almost sure
identity $f_m(C)=\varphi_m(\tau_S)$. The map
$k\mapsto\varphi_{d-1}(k)=k(d+2-k)$ is strictly increasing on
$1\le k\le\frac{d+2}{2}$, so distinct admissible values of $\tau_S$ produce
distinct facet numbers, and the event
$\{f_m(C)=\varphi_m(k)\ \forall m\}$ coincides, up to a null set, with
$\{\tau_S=k\}$. The probabilities are those of
Theorem~\ref{thm:main-walk}.
\end{proof}

\begin{remark}[combinatorial types]\label{rem:types}
For $d+2$ points in general position the convex hull is a simplicial
polytope with $d+1$ or $d+2$ vertices. By the classification presented in
Gr\"unbaum's book \cite[Section~6.1]{gruenbaum2003}, there are exactly
$\lfloor d/2\rfloor+1$ combinatorial types $T^d_0,\dots,T^d_{\lfloor
d/2\rfloor}$ of such polytopes, the type is determined by the number of
facets, and $T^d_m$ has $(m+1)(d+1-m)$ facets; moreover, the type of the
hull of a configuration in general position is $T^d_{\tau-1}$ with $\tau$
the size of the smaller Radon part (this is also visible in
Corollary~\ref{cor:fvector}). Theorem~\ref{thm:main-faces} is therefore
equivalent to the statement that $C$ has combinatorial type $T^d_m$ with
probability
\[
\bigl(2-\mathbf 1_{\{m=d/2\}}\bigr)\,\frac{A(d+1,m)}{(d+1)!},
\qquad m\in\{0,1,\dots,\lfloor d/2\rfloor\}.
\]
In exactly this form the result appears in
\cite[Theorem~3.17]{kabluchkopanzo2026}; see Remark~\ref{rem:kp} for a
comparison of the two proofs.
\end{remark}

\begin{corollary}[expected number of facets]\label{cor:expected-facets}
Under the assumptions of Theorem~\ref{thm:main-walk},
\[
\E\bigl[f_{d-1}(C)\bigr]=\frac{(d+2)(3d+5)}{12}.
\]
\end{corollary}

\begin{proof}
Let $D_n$ denote the number of ascents of a uniformly random permutation of
$\{1,\dots,n\}$, so that $\P(D_n=j)=A(n,j)/n!$. Unfolding the two sign
classes as in the proof of Theorem~\ref{thm:main-walk} (the value
$N\in\{k,d+2-k\}$ of the number of cyclic ascents satisfies
$\P(N=j+1)=A(d+1,j)/(d+1)!$ for $0\le j\le d$, and the number of facets is
$N(d+2-N)$), we get, with $n=d+1$,
\[
\E\bigl[f_{d-1}(C)\bigr]
=\sum_{j=0}^{n-1}(j+1)(n-j)\,\frac{A(n,j)}{n!}
=\E\bigl[(D_n+1)(n-D_n)\bigr].
\]
Write $D_n=\sum_{i=1}^{n-1}\eta_i$ with
$\eta_i=\mathbf 1\{\pi(i)<\pi(i+1)\}$. Then $\E\eta_i=\frac12$, and for
$i<j$ the covariance $\operatorname{Cov}(\eta_i,\eta_j)$ vanishes unless
$j=i+1$, in which case
$\E[\eta_i\eta_{i+1}]=\P\bigl(\pi(i)<\pi(i+1)<\pi(i+2)\bigr)=\frac16$.
Hence
\[
\E D_n=\frac{n-1}{2},\qquad
\Var D_n=\frac{n-1}{4}+2(n-2)\Bigl(\frac16-\frac14\Bigr)
=\frac{n+1}{12}.
\]
Therefore
\[
\E\bigl[(D_n+1)(n-D_n)\bigr]
=n+(n-1)\,\E D_n-\E D_n^2
=n+\frac{(n-1)^2}{2}-\frac{n+1}{12}-\frac{(n-1)^2}{4},
\]
and substituting $n=d+1$ gives
\[
(d+1)+\frac{d^2}{4}-\frac{d+2}{12}
=\frac{3d^2+11d+10}{12}
=\frac{(d+2)(3d+5)}{12}. \qedhere
\]
\end{proof}

For $d=2$ this is $\E[f_1]=\frac{11}{3}$, matching
$3\cdot\frac13+4\cdot\frac23$ from Example~\ref{ex:small-d}; for $d=3$ it is
$\frac{35}{6}$. Expected face numbers of convex hulls of random walks with
an arbitrary number of steps were computed in
\cite{Expectednumberoffaces} via hyperplane arrangements and Weyl chambers;
Theorem~\ref{thm:main-faces} complements those results in the special case
$n=d+2$ by identifying the full distribution, not only the expectation, of
the face vector.

\section{Asymptotics as $d\to\infty$}\label{sec:asymptotics}

\begin{proposition}\label{prop:asymp}
Fix $k\ge1$. Under the assumptions of Theorem~\ref{thm:main-walk},
\[
\P(\tau_S=k)\ \sim\ \sqrt{\frac{2}{\pi(d+1)}}\;
\Bigl(\frac{ek}{d+1}\Bigr)^{d+1},
\qquad d\to\infty .
\]
\end{proposition}

\begin{proof}
By \eqref{eq:worpitzky} with $n=d+1$,
\[
A(d+1,k-1)=\sum_{i=0}^{k-1}(-1)^{i}\binom{d+2}{i}(k-i)^{d+1}
=k^{d+1}\Bigl(1+O\bigl(d^{\,k}(1-\tfrac1k)^{d+1}\bigr)\Bigr)
\ \sim\ k^{d+1},
\]
since for $1\le i\le k-1$ the ratio of the $i$-th term to $k^{d+1}$ is at
most $\binom{d+2}{i}(1-\frac1k)^{d+1}\to0$. (For $k=1$, $A(d+1,0)=1$
exactly.) Hence, using Theorem~\ref{thm:main-walk} and Stirling's formula
$(d+1)!\sim\sqrt{2\pi(d+1)}\,\bigl(\frac{d+1}{e}\bigr)^{d+1}$,
\[
\P(\tau_S=k)=\frac{2A(d+1,k-1)}{(d+1)!}
\sim\frac{2k^{d+1}}{\sqrt{2\pi(d+1)}}\Bigl(\frac{e}{d+1}\Bigr)^{d+1}
=\sqrt{\frac{2}{\pi(d+1)}}\Bigl(\frac{ek}{d+1}\Bigr)^{d+1}. \qedhere
\]
\end{proof}

It is instructive to compare with the i.i.d.\ Gaussian sample. Combining
Theorem~\ref{thm:fnp} with the asymptotics of David
\cite{davidsamplemean63}, Frick, Newman and Pegden
\cite{frick2024youdensdemonsylvestersproblem} record that, for fixed $k$,
\begin{equation}\label{eq:gauss-asymp}
\P(\tau_X=k)\ \sim\
2\left(\frac{k^{\,d+1-k}\,e^{\,d+2-2k}}
{2\,(k!)^2\,(d+2)^{\,d-3k+1}\,(2\pi)^{\,d+2-k}}\right)^{1/2},
\qquad d\to\infty .
\end{equation}
Thus $-\log\P(\tau_X=k)=\bigl(\tfrac12+o(1)\bigr)\,d\log d$, whereas
Proposition~\ref{prop:asymp} gives
$-\log\P(\tau_S=k)=\bigl(1+o(1)\bigr)\,d\log d$: strongly unbalanced Radon
partitions are far rarer for a random walk than for an i.i.d.\ Gaussian
sample. In both models, however, the bulk of the distribution of $\tau$
lives at distance of order $\sqrt d$ from the maximal value
$\lfloor\frac{d+2}{2}\rfloor$. For the walk this can be made precise in the
following form.

\begin{corollary}[half-normal limit]\label{cor:clt}
Under the assumptions of Theorem~\ref{thm:main-walk},
\[
\frac{\frac{d+2}{2}-\tau_S}{\sqrt{(d+2)/12}}
\ \xrightarrow[d\to\infty]{d}\ \lvert Z\rvert,
\qquad Z\sim\mathcal N(0,1).
\]
\end{corollary}

\begin{proof}
By the proof of Theorem~\ref{thm:main-walk}, the number $N$ of cyclic
ascents satisfies $\P(N=j+1)=A(d+1,j)/(d+1)!$, i.e.\ $N\eqd 1+D_{d+1}$,
where $D_{d+1}$ is the ascent count of a uniform permutation of
$\{1,\dots,d+1\}$, and $\tau_S=\min(N,d+2-N)=\frac{d+2}{2}
-\lvert N-\frac{d+2}{2}\rvert$. The summands
$\eta_i=\mathbf 1\{\pi(i)<\pi(i+1)\}$, $1\le i\le d$, form a stationary
$1$-dependent sequence, so the central limit theorem for $m$-dependent
sequences \cite{hoeffdingrobbins1948} applies: with
$\E N=\frac{d+2}{2}$ and $\Var N=\Var D_{d+1}=\frac{d+2}{12}$ (computed in
the proof of Corollary~\ref{cor:expected-facets}),
\[
\frac{N-\frac{d+2}{2}}{\sqrt{(d+2)/12}}\xrightarrow{d}\mathcal N(0,1).
\]
Applying the continuous mapping $x\mapsto\lvert x\rvert$ gives the claim.
\end{proof}

A limit theorem of the same kind, phrased for combinatorial types and
deduced from the classical central limit theorem for Eulerian numbers,
appears in \cite[Remark~3.20 and Corollary~3.21]{kabluchkopanzo2026}.

\section{Concluding remarks}\label{sec:concluding}

\begin{enumerate}
\item\textbf{More than $d+2$ points.} For $n\ge d+3$ points the Gale dual is
a configuration of $n$ points in $\R^{\,n-d-1}$ and Radon partitions
correspond to linear separations. The computation behind
Lemma~\ref{lem:transform} transfers verbatim: for $S=XA$ with
$A\in\GL_n(\R)$, the kernel of $\widehat S$ is the image under $A^{-1}$ of
the space of vectors orthogonal to the rows of $X$ and to
$w=(A^{-1})^{T}\ones$. It would be interesting to find, for Gaussian walks
with $n\ge d+3$ points, an analogue of the explicit dual distribution of
Theorem~\ref{thm:main-gauss}, and to determine the distribution of the sizes
of the parts of the Radon partitions. For i.i.d.\ Gaussian samples, Radon
partitions of $n\ge d+3$ points have recently been studied by White
\cite{white2025radon}, and unimodality properties of the distribution of the
part sizes were obtained in \cite{chan2025unimodality}; explicit
distributional answers in the walk setting are not known to us. We also
mention that for $n=d+2$ points with beta, beta prime, or spherical uniform
distributions, and for several conic (spherical) analogues including
positive hulls of random walks and bridges, the refined problem is solved in
\cite{kabluchkopanzo2026}; for related distributional results on random
cones obtained via Gale duality see \cite{kabluchko2026cones}.

\item\textbf{Intermediate mixing.} Proposition~\ref{prop:multiwalk}
interpolates between Youden's demon problem ($r=d+2$) and the Eulerian
formula of Theorem~\ref{thm:main-walk} ($r=1$). For $1<r<d+2$ the answer is
an explicit orthant probability of a degenerate Gaussian vector; we do not
know a closed form, and even the case of two walks ($r=2$) seems
interesting. In view of the universality in Theorem~\ref{thm:main-walk} one
may also ask which parts of Proposition~\ref{prop:multiwalk} survive when
the Gaussian steps are replaced by exchangeable ones.

\item\textbf{Beyond exchangeability.} The proof of
Theorem~\ref{thm:main-walk} uses exchangeability twice: to break ties
(Lemma~\ref{lem:noties}) and to average over the stabilizer of the first
increment. It is natural to ask for the distribution of $\tau_S$ for walks
with stationary, ergodic, but not exchangeable increments, where the
universal Eulerian answer is expected to fail; we do not know what replaces
it.

\item\textbf{Youden's demon for dependent samples.}
By Theorem~\ref{thm:main-gauss}, every matrix $A$ gives a sign-pattern
problem for a centered Gaussian vector on $\ones^\perp$. Conversely, every
nondegenerate centered Gaussian law on this hyperplane can be obtained in
this way. The remaining difficulty is therefore not the representation of the
law, but the evaluation of the corresponding orthant probabilities. Apart
from low-dimensional cases and special structures such as the walk matrix,
closed formulas seem rare.
\end{enumerate}

\section*{Funding}
The authors received no financial support.

\section*{Declarations}
\noindent\textbf{Data availability} This manuscript has no associated data.\\
\noindent\textbf{Ethical conduct} Not applicable.\\
\noindent\textbf{Conflicts of interest} The author declares that there is no conflict of interest.

\end{document}